%% file: main.tex
\documentclass[a4paper]{article}
\usepackage[margin=.8in]{geometry}
\usepackage{indentfirst}
\title{On Randomization in Smooth Convex Optimization\\ and Beating the Silver Exponent}

\author{Benjamin Grimmer\footnote{Johns Hopkins University, Department of Applied Mathematics and Statistics, \texttt{grimmer@jhu.edu}}
    \and
    Kevin Shu\footnote{California Institute of Technology, Computational and Mathematical Sciences, \texttt{kshu@caltech.edu}}
    \and
    Alex L.\ Wang\footnote{Purdue University, Daniels School of Business, \texttt{wang5984@purdue.edu}}}

\input{header}
\usetikzlibrary{arrows.meta,decorations.pathreplacing}
\providecommand{\join}{\mathbin{\bowtie}}

\newif\ifconcretegd
\concretegdtrue
\ifconcretegd
    \newcommand{\gdstepsfile}{gd_steps_alt.tex}
    \newcommand{\concretep}{p=5/21}
\else
    \newcommand{\gdstepsfile}{gd_steps.tex}
    \newcommand{\concretep}{p\approx 0.23849}
\fi

\begin{document}
\date{}
\maketitle

\begin{abstract}
    This work demonstrates the strict improvements from randomization in the worst-case performance of first-order methods for smooth convex minimization. We show two such gains in expectation: Among all fixed-step gradient methods, the OGM-G algorithm attains the best-possible guarantee on the final gradient norm. We provide a randomized method using a single coin flip with a constant factor strictly smaller than OGM-G or any fixed-step method can offer. Among all fixed schedules of $N$ stepsizes for gradient descent, the silver stepsizes attain the best possible order of convergence $O(N^{-1.271\dots})$ on the final objective gap. We provide a randomized stepsize schedule, flipping at most one coin per iteration, attaining a faster order of convergence, by a polynomial factor in $N$, than the silver stepsizes or any fixed schedule.
\end{abstract}

\input{intro.tex}
\input{background.tex}
\input{randomized_ogm.tex}
\input{\gdstepsfile}
\input{conclusions.tex}

\paragraph{Acknowledgments.} Benjamin Grimmer's contribution to this work was supported by the Air Force Office of Scientific Research under grant FA9550261B093. Alex L. Wang and Kevin Shu were supported by grants of access to OpenAI models through the ChatGPT for Academic Researchers program.

\paragraph{AI Declaration} The proofs of the main theorems and drafting this text were aided by substantial interaction with AI tools including ChatGPT Astra and Claude. The authors claim full responsibility for the claims made in this text.
\bibliographystyle{plain}
\bibliography{references}
\end{document}

%% file: header.tex
\usepackage{amssymb,amsmath,amsthm}
\usepackage{enumerate}
\usepackage{hyperref}
\usepackage[capitalize]{cleveref}
\usepackage{enumitem}
\usepackage{color}
\usepackage{cancel}
\usepackage[all, cmtip]{xy}
\usepackage{tikz}
\usetikzlibrary{shapes}
\usepackage{svg}
\usepackage{import}
\usepackage{optidef}

\usepackage[utf8]{inputenc} 
\usepackage[T1]{fontenc}    
\usepackage{hyperref}       
\usepackage{url}            
\usepackage{booktabs}       
\usepackage{amsfonts}       
\usepackage{nicefrac}       
\usepackage{microtype}
\usepackage{multirow}
\usepackage{xfrac}
\usepackage{titlesec}
\usepackage{caption}
\usepackage{subcaption}
\usepackage{amsmath} 
\usepackage{float}
\usepackage{algorithm}
\usepackage{algpseudocode}
\usepackage{multicol}

\titleformat{\subsubsection}
{\normalfont\normalsize\bfseries}{\thesubsubsection}{1em}{}

\usepackage{graphicx}

\usepackage{appendix}
\numberwithin{equation}{section}

\newcommand{\inclu}[0] {\ar@{^{(}->}}

\newcommand{\R}{\mathbb{R}}

\newcommand{\E}{\mathbb{E}}

\newtheorem{thm}{Theorem}[section]
\newtheorem{theorem}{Theorem}[section]

\newtheorem{lemma}[thm]{Lemma}

\newtheorem{remark}{Remark}

\crefname{claim}{claim}{claims}
\Crefname{claim}{Claim}{Claims}
\crefname{lem}{lemma}{lemmas}
\Crefname{lem}{Lemma}{Lemmas}
\crefname{algorithm}{algorithm}{algorithms}
\Crefname{algorithm}{Algorithm}{Algorithms}

\usepackage{mathtools}

\usepackage[T1]{fontenc}
\usepackage{lmodern}

%% file: intro.tex
\section{Introduction}
We study the role of randomization in the basic problem of smooth convex optimization via gradient methods. Recent developments have established sharp limitations on the performance of first-order methods using fixed update weights in several classical settings. We show that two such limitations can be overcome by allowing algorithms to randomly select their stepsize coefficients. 

Formally, we consider the minimization of $L$-smooth convex functions $f :\R^d \rightarrow \R$ with a minimizer $x_\star \in \R^d$. Here $L$-smooth means the function has an $L$-Lipschitz continuous gradient and we will assume access to an oracle reporting function values $f(x)$ and gradients $\nabla f(x)$ at any point $x$. Denote by $\mathcal{F}_{L}$ the set of all such $L$-smooth convex functions with a minimizer. A problem instance is then defined by a function $f\in \mathcal{F}_{L}$ and an initialization $x_0\in\R^d$. By translation invariance, we can assume $x_0=0$ without loss. So each problem instance can be identified with a function $f\in \mathcal{F}_{L}$.

To solve such problems, we consider first-order methods with a fixed query budget $N$. Such an algorithm chooses a sequence of query points $x_0, \dots, x_{N} \in \R^d$ so that each $x_i$ is only allowed to depend on $f(x_j)$ and $\nabla f(x_j)$ for $j < i$, and potentially an algorithm's internal randomness. The quality of a first-order method will be measured either by the final gradient norm squared $\|\nabla f(x_N)\|^2$ or by the final objective gap $f(x_N) - f(x_\star)$.

A central goal in the complexity theory of first-order methods is to characterize the best worst-case guarantees achievable within a fixed oracle budget. For smooth convex optimization, a substantial literature has grown, establishing matching upper and lower bounds~\cite{nemirovsky1983complexity,nesterov1983method}. More recent works~\cite{kim2016ogm,drori2017exact,altschuler2023silver,grimmer2024composing,ye2026silver,jeong2026silverratesharpgradient} have established optimal leading constants and convergence exponents for several particularly fundamental classes of algorithms.

Two such developments are particularly relevant to this work. The first establishes the optimal leading constant for minimizing gradient norms using fixed-step first-order methods. The second establishes the optimal convergence exponent for minimizing the objective gap using gradient descent with fixed stepsizes.
\begin{center}
    {\it Our main results show that simple randomized schedules strictly outperform the best fixed choices.}    
\end{center}
In the first case, our randomized method uses a single coin flip to beat the fixed-step lower bound by a constant factor. In the second case, we recursively apply a similar randomization technique, compounding the benefits to beat the fixed-step lower bound by a polynomial factor in $N$. Below we summarize these two areas and our contributions to them.

\paragraph{Contribution 1 (Reducing Gradient Norms).} One particularly well-studied family of algorithms is that of fixed-step first-order methods (FSFOMs). An $N$-step FSFOM is described by a lower triangular matrix of stepsize coefficients $H$ such that each iteration $i=0,\dots, N-1$ sets
\begin{equation*}
    x_{i+1} = x_{i} - \frac{1}{L}\sum_{j=0}^{i} H_{i,j} \nabla f(x_j).
\end{equation*}
Such algorithms capture, for example, gradient descent and common momentum schemes~\cite{kim2016ogm,kim2018ogmg,nesterov1983method,Polyak1963}. Here we seek to optimize the final gradient norm squared relative to the initial suboptimality. The optimal FSFOM for this criterion is OGM-G~\cite{kim2018ogmg}. Grimmer, Jo, and Park~\cite{grimmer2026minimax} established this optimality among FSFOMs provided $d\geq N+2$, showing OGM-G attains
\begin{equation*}
    \inf_{H\in\mathbb{R}^{N\times N}_{tri}} \sup_{f\in \mathcal{F}_L} \frac{\frac{1}{2L} \|\nabla f(x_N)\|^2}{f(x_0)-f(x_\star)} = \frac{2 + o(1)}{N^2}.
\end{equation*}
In particular, they show that OGM-G is the unique optimal FSFOM. So, for each fixed budget $N$, any alternative choice of the coefficient matrix $H$ strictly worsens the guarantee.

This raises the question of whether methods that are not fixed-step can improve the leading constant (see \cref{subsec:minimax_fsfom}). Our first result shows that if one allows the stepsize matrix $H$ to be chosen randomly, this exact optimal guarantee can be strictly improved. In particular, we show it suffices to flip a single coin, independent of the given problem, to randomly select one of two predetermined FSFOMs to be run for all $N$ iterations.
\begin{theorem}
    \label{thm:random_ogm_g}
    There exists a randomized algorithm and a constant $\epsilon > 0$ so that for all $L$-smooth convex functions $f$,
    \[
        \frac{\frac{1}{2L}\E[\|\nabla f(x_N)\|^2]}{f(x_0)-f(x_\star)} \le \frac{2 - \epsilon + o(1)}{N^2}.
    \]
    In particular, an algorithm that randomly selects one of two $H$ matrices has $\epsilon=0.012$ and outperforms the worst-case of any FSFOM using a single $H$ matrix in expectation for $N$ large enough.
\end{theorem}

Our method combines ideas from the OGM-G~\cite{kim2018ogmg} and Lemniscate~\cite{kim2026lemniacc} algorithms. These two algorithms both optimize for the final gradient norm but relative to different initial conditions, the initial suboptimality and the initial distance squared to the minimizer, respectively. Based on these, we construct two methods sharing a common initial sequence of iterations whose subsequent analyses yield complementary error terms. By choosing the randomization probabilities appropriately, these terms cancel in expectation, yielding a stronger worst-case guarantee.

Constructions that randomize between more FSFOMs can achieve a better constant. Our initial explorations with AI tools found an improvement with $\epsilon \geq 0.04$. Rather than pursuing such constants, we restrict our focus to demonstrating the potential for strict gains via randomization. Thus we leave open the problem of minimizing the constant over such randomized methods. 

\paragraph{Contribution 2 (Accelerating Gradient Descent).}
Next we consider randomized stepsize schedules for gradient descent. For a given vector $h = (h_0, \dots, h_{N-1}) \in \R^{N}$, gradient descent with stepsize schedule $h$ defines the query point at each iteration $i=0,\dots,N-1$ by
\[
    x_{i+1} = x_{i} - \frac{h_{i}}{L} \nabla f(x_i).
\]
Thus gradient descent is exactly the special case of FSFOMs with diagonal $H$. Setting $h_i=1$ gives a convergence rate both in final objective gap and gradient norm squared of $O(N^{-1})$. The breakthrough of silver stepsizes by Altschuler and Parrilo~\cite{altschuler2023silver} yields faster objective gap convergence rates of order $O(N^{-1.27155\dots})$. The exact power here is the silver exponent $\alpha = \log_2(1+\sqrt{2})$. Extensions to gradient norm guarantees were given by~\cite{grimmer2025accelerated}.

Given a sufficiently large dimension, the works~\cite{ye2026silver,jeong2026silverratesharpgradient} subsequently proved that no fixed schedule of stepsizes can achieve a strictly larger exponent, i.e.,
\begin{equation*}
    \inf_{h\in\mathbb{R}^{N}} \sup_{f\in \mathcal{F}_L} \frac{f(x_N)-f(x_\star)}{\frac{L}{2}\|x_0-x_\star\|^2} = \Theta\left(\frac{1}{N^{\alpha}}\right).
\end{equation*}
Our second result shows that a simple randomized schedule of stepsizes can strictly improve upon the silver exponent. In particular, we show it suffices to consider a procedure that flips at most one coin per iteration. For our analysis, we consider only query budgets $N=3^m-1$ with integer $m$ and use the following stepsizes:

Let $q = 118/29$ and at each iteration $i=0,\ldots,N-1$, write $i+1$ uniquely as 
\begin{equation*}
    i+1 = 3^k(3j + \ell) \qquad \text{with nonnegative integers $k,j$ and $\ell\in\{1,2\}$.}
\end{equation*}
If $\ell=1$, flip a coin that is heads with probability $\concretep$, given explicitly in~\eqref{eq:concrete_rule}. Then set the stepsize as
\begin{equation} \label{eq:simple-random-steps}
    h_i = \begin{cases}
        1 + \frac{4}{29}q^k & \text{if } \ell=1 \text{ and heads} \\
        1 + \frac{19}{29}q^k & \text{if } \ell=1 \text{ and tails} \\
        2 + (q-3)q^k - h_{i-3^k} & \text{if } \ell=2.
    \end{cases}
\end{equation}
Note the coin flip at iteration $i$ determines the stepsize both at $i$ and $i+3^k$. These are defined such that regardless of the coin, the pair of stepsizes sums deterministically to $2+(q-3)q^{k}$.

\begin{theorem}
    \label{thm:random_gd}
    For any $L$-smooth convex function $f$ with minimizer $x_\star$ and $N=3^{m}-1$, gradient descent with stepsizes sampled as in~\eqref{eq:simple-random-steps} satisfies
    \[
        \frac{\E[f(x_N) - f(x_\star)]}{\frac{L}{2}\|x_0-x_\star\|^2} \leq \frac{1}{(N+1)^{\beta}} \qquad \text{and} \qquad
        \frac{\E[\frac{1}{2L}\|\nabla f(x_N)\|^2]}{f(x_0)-f(x_\star)} \leq \frac{1}{(N+1)^{\beta}}
    \]
    where $\beta = \log_3(q) = 1.27742\ldots > \alpha = \log_2(1+\sqrt{2}) = 1.27155\ldots$.
\end{theorem}
The basic idea behind the construction of~\eqref{eq:simple-random-steps} is to modify the authors' earlier work on composing gradient descent schedules in \cite{grimmer2024composing} to allow for randomized stepsize choices. In particular, our constructions will be based on randomized analogues of the s-composable sequences in that earlier work. This methodology produces $h$ recursively by taking three independently sampled shorter stepsize schedules and concatenating them separated by large single steps. The improved exponent $\beta$ arises from this as the procedure triples the schedule length while improving our convergence guarantee by a factor of $q = 118/29$.

As with our first result, our primary aim is to establish the benefits of randomization through a simple, explicit construction. By working with AI tools, we found that it is possible to improve this exponent $\beta$ further to at least $1.32$. Doing so required more complicated methods and recursive composition structures. Since our main value is demonstrating such gains are possible, we leave the search for the best possible exponent from a randomized gradient descent algorithm open.

\paragraph{Outline.} In the body of this paper, we will give some background information on existing first-order methods and their history. Section~\ref{sec:random_ogmg} first develops our randomized gradient norm minimization algorithm that improves on OGM-G using a single coin flip to select between two methods. Then, Section~\ref{sec:random_gd} develops our randomized gradient descent algorithm, recursively applying this randomized analysis idea.

\subsection{Further Questions}
The two advances that we demonstrate raise a number of interesting questions.

\paragraph{Can we obtain similar guarantees with deterministic algorithms?} While it is not possible to improve on either the constant factor of the convergence rate for gradient norm minimization or the exponent for gradient descent using deterministic fixed-step first-order methods, this leaves open the question of whether deterministic algorithms which choose stepsizes \emph{adaptively} can outperform any FSFOM.

Concurrent with our work, Divilkovskiy~\cite{divilkovskiy2026adaptivegradientdescentbreaks} showed an adaptive gradient descent method that also exceeds the silver rate, attaining an intermediate exponent of $51/40=1.275\in(\alpha, \beta)$. Their method admits a randomized variant, providing a similar value to our Theorem~\ref{thm:random_gd}, specialized to objective gaps. Whether one can identify adaptive methods matching our randomized gradient descent schedule or, more generally, our randomized FSFOM gradient norm method is an interesting future direction.

\paragraph{How different are the classes of randomized and deterministic algorithms?}
In minimax optimal terms, there is a strict separation between randomization and adaptive methods. Consider $N=1$-step algorithms and measuring performance by the final gradient norm squared relative to the initial suboptimality. Here, one can readily show that a randomized single step\footnote{In particular, letting $b>1$ be the unique solution to $e^{b-1}=b+1/2$, one achieves a guarantee of $1/(2b+1)\approx0.2121$ by taking stepsize one with probability 1/2 and stepsize $\min\{1+Z,b\}$ with $\mathrm{Exp}(1)$ distributed $Z$ otherwise.} can guarantee the expected norm squared is less than $0.2121$. In contrast, the best single adaptive step cannot do better than $1/4$. So it is hypothetically possible that our stronger exponent $\beta$ is beyond the reach of deterministic adaptive schemes. Understanding how these complexities behave with $N$ is left open.

One can see the additional strength of randomized methods over adaptive methods in terms of quantities available to their analysis. A convergence guarantee for an adaptive method can only use inequalities between the iterates realized by running the algorithm, i.e., $Q_{i,j}\geq 0$ in~\eqref{eq:Q-definition} between iterates $x_i$ and $x_j$. In contrast, the analysis of a randomized algorithm can consider inequalities between iterates produced by different realizations. Hence, one is not limited to reasoning purely about observed values. This difference manifests in the nature of our convergence proofs compared to those of~\cite{divilkovskiy2026adaptivegradientdescentbreaks}.

\paragraph{What are the optimal parameters of these randomized methods?} We have established leading constants $2-\epsilon\approx 1.988$ and exponents $\beta \approx 1.27742$ for our considered relatively simple randomized methods, strictly improving over the fixed-step setting. Even for small $N$, the structure of optimal randomization algorithms remains unclear.
For strongly convex one-dimensional functions, Altschuler and Parrilo \cite[Theorem~1.2]{altschuler2024arcsine} obtain acceleration by drawing the stepsizes independently from the inverse arcsine distribution. Their results may provide some insight into what optimal methods may look like.

\paragraph{Do randomization benefits extend to stochastic smooth convex optimization?} The exact minimax optimal stepsize for stochastic gradient descent given only an unbiased, bounded-variance gradient oracle was recently determined by Grimmer and Shen~\cite{grimmer2026exacttheoryoptimalstepsizes}, assuming sufficiently large dimension and variance. The lower bound provided there only applies against fixed stepsize schedules. Hence, the same opportunities exploited here may exist there as well.

\subsection{Notation and Conventions} 
Throughout this paper, we will use the notation $g_i = \frac{1}{L}\nabla f(x_i)$, $f_i = f(x_i)$, and $x^+ = x - \frac{1}{L} \nabla f(x)$. We will also let $f_* = f(x_\star)$. The fundamental inequality (also known as the interpolation condition~\cite[Theorem 4]{taylor2017interpolation}) for smooth convex functions is that between any pair of points $x_i$ and $x_j$, one has that
\begin{equation}\label{eq:Q-definition}
    Q_{i,j}:= f_i-f_j-L\langle g_j,x_i-x_j\rangle-\frac L2\|g_i-g_j\|^2\geq 0.
\end{equation}
For a proper closed convex function $\phi$ and $L>0$, write its Moreau envelope with parameter $L$ as
\[
    \phi_L(x) = \min_y \{\phi(y) + \frac{L}{2}\|x-y\|^2\}.
\]
The function $\phi_L$ is convex and $L$-smooth.
Conversely, every convex $L$-smooth $f$ admits a representation $f=\phi_L$ for a proper closed convex $\phi$ \cite[Theorem~2.1]{bauschke2010baillon}. The minimizer in the envelope formula is $x^+$, so
\[
    \phi(x^+) = f(x) - \frac{1}{2L}\|\nabla f(x)\|^2,
\]
and the optimality condition gives
\[
    \nabla f(x)\in\partial\phi(x^+).
\]
In particular, $\phi(x_\star) = f(x_\star)$, and $x_\star$ is a minimizer of $\phi$.

At times in our analysis, the Moreau envelope representation via $\phi$ will be more natural to work with. As notations, whenever a function $f \in \mathcal{F}_{L}$ is fixed, we will let $\phi$ be a convex function so that $\phi_{L} = f$, and similarly define $\phi_i = \phi(x_i^+) = f_i - \frac{L}{2}\|g_i\|^2$.

%% file: background.tex
\section{Background and Preliminaries}

Before presenting our algorithms and analyses formally, we discuss the state-of-the-art among related deterministic and fixed-step methods. Two analysis techniques from deterministic methods will play key roles for us. Namely, the OGM-G method's potential function proof of~\cite{lee2021geometric} and the s-composable structure of~\cite{grimmer2024composing}.

\subsection{OGM and a Minimax Optimality that Resists Randomization}
\label{subsec:minimax_fsfom}
Perhaps the most studied setting of smooth convex optimization seeks to reduce the final objective gap. This optimal order of $O(N^{-2})$ is well known. It was first established deterministically by Nesterov's accelerated method \cite{nesterov1983method} with a matching oracle lower bound by Nemirovsky and Yudin \cite{nemirovsky1983complexity}. Kim and Fessler~\cite{kim2016ogm} presented the first analysis of the optimized gradient method (OGM). Drori \cite[Theorem~3]{drori2017exact} proved an exactly matching lower bound for deterministic first-order methods in sufficiently high dimension. More precisely, for any $N \ge 1$, there exists an $L$-smooth convex function $f^{hard}$ such that for any such method using $N$ oracle calls that satisfies a gradient span condition, we have
\[
    f^{hard}(x_N) - f^{hard}(x_\star) \ge \tau_N^{OGM} \frac{L\|x_0-x_\star\|^2}{2}.
\]
If $x_0, \dots, x_N$ are chosen by the OGM algorithm, then for any $L$-smooth convex function $f$,
\[
    f(x_N) - f(x_\star) \le \tau_N^{OGM} \frac{L\|x_0-x_\star\|^2}{2}.
\]
The same hard function works for every sequence of iterates satisfying the span condition \cite[eqs.~(3.10)--(3.11)]{drori2017exact}. So their result also shows that no randomized algorithm can improve upon the normalized suboptimality $\tau_N^{OGM}$ for any $N$. Asymptotically, $\tau_N^{OGM}=(2+o(1))/N^2$, forming a barrier neither deterministic nor randomized methods can pass.

As summarized in our introduction, a similar but critically different optimality result has been established for gradient norm minimization. For a substantial length of time, it was unknown whether an accelerated $O\left(L(f(x_0) - f(x_\star))/N^2\right)$ rate could be achieved for $\|\nabla f(x_N)\|^2$. This was first shown through the OGM-G algorithm due to Kim and Fessler~\cite{kim2018ogmg}. They obtained OGM-G by applying the anti-transposition operation to the stepsize matrix for OGM (a technique which is now known as $H$-duality \cite{kim2023duality}). OGM-G guarantees
\[
    \frac{\|\nabla f(x_N)\|^2}{2L} \le \tau_N^{OGM} (f(x_0) - f(x_\star)).
\]
Grimmer, Jo, and Park \cite{grimmer2026minimax} subsequently proved the exact optimality of OGM-G among FSFOMs.

This lower bound, however, does not operate by providing a single hard problem instance. Instead, it only establishes for each fixed $H$ that an associated hard problem instance exists. This difference leaves open the possibility for randomized (or adaptive) methods to outperform OGM-G. Our Theorem~\ref{thm:random_ogm_g} shows this is possible.

\subsection{Analysis of OGM-G} \label{subsec:ogmg}
We will be adapting the analysis of OGM-G to a modified algorithm in a later section, so it is useful to have established the basic analysis at a high level. The presentation given here is derived from \cite{lee2021geometric}.

The OGM-G algorithm is defined using a sequence of parameters $\theta_0, \theta_1, \dots, \theta_N \ge 0$, which are defined in reverse order by setting $\theta_N = 1$, and solving for $\theta_k$ in the equations
\[
    \theta_k^2 - \theta_k  = \theta_{k+1}^2,\text{ for }k \ge 1,
\]
and 
\[
    \theta_0^2 - \theta_0 = 2\theta_1^2.
\]
With these parameters in mind, the most natural way to define OGM-G is in terms of the following Lyapunov function: for $k \ge 1$,
\[
    U_k = \frac{1}{\theta_k^2} \left[\phi_k - \phi_{N} + L\langle g_k, x_{k-1}^+ - x_k^+\rangle\right] + \frac{L}{\theta_k^4}\langle z_k - x_{k-1}^+, z_k - x_N^+\rangle,
\]
where $z_k$ is an auxiliary iterate sequence used in OGM-G's definition below.
We will also let $U_0 = \frac{2}{\theta_0^2}(f_0 - \phi_N)$. The ultimate goal of the algorithm is to define each $x_k$ and $z_k$ in such a way that 
\begin{equation}
    \label{eq:ogm_potential_monotone}
    L\|g_N\|^2 = U_N \le \dots \le U_0.
\end{equation}
Given this chain of inequalities, one immediately obtains the desired final bound
\[
    \frac{2}{\theta_0^2}(f_0 - f_\star) \ge L\|g_N\|^2.
\]

The updates used to define OGM-G are then designed to ensure that the inequalities in \eqref{eq:ogm_potential_monotone} hold.
One can verify this by using the nonnegative quantities $Q_{i,j}\geq 0$ in~\eqref{eq:Q-definition} and the updates for $k\geq 1$,
\begin{align*}
    x_k &= \left(1 - \frac{1}{\theta_k}\right)^2x_{k-1}^+ + \left[ 1- \left(1 - \frac{1}{\theta_k}\right)^2\right]z_k\\
    z_{k+1} &= z_k - \theta_k g_k,
\end{align*}
together with the initialization that $z_0 = x_0$ and $z_1 = z_0 - \frac{\theta_0 + 1}{2}g_0$. Namely, these choices establish that
\begin{equation}\label{eq:ogmg-decrement}
     U_k-U_{k+1}  = \frac{1}{\theta_{k+1}^2}\left(Q_{k,k+1}+\frac{1}{\theta_{k}}Q_{N,k}\right)\ge 0.
\end{equation}

\subsection{Gradient Descent and Analysis via s-Composability}
For a constant stepsize $h_i=s$ with $0<s\leq 1$, Drori and Teboulle \cite[Theorems~3.1 and~3.2]{drori2014performance} obtained the sharp worst-case bound
\[
 f(x_N)-f_\star\leq \frac{L\|x_0-x_\star\|^2}{4Ns+2}.
\]
More generally, among predetermined nonnegative stepsizes, the silver schedule \cite{altschuler2023silver} achieves the optimal exponent $\alpha = \log_2(1+\sqrt 2)$. This is matched by the lower bounds of Ye and Liu \cite{ye2026silver} and Jeong and Hong~\cite{jeong2026silverratesharpgradient}. 

Only limited results exist using randomization to improve worst-case theory for gradient descent. For strongly convex one-dimensional functions, Altschuler and Parrilo \cite[Theorem~1.2]{altschuler2024arcsine} obtain acceleration by drawing the stepsizes independently from the inverse arcsine distribution. Recent discussions
of randomized stepsize schedules appear in both~\cite{altschuler2026hedging-news} and~\cite{grimmer2026subgameperfection-news} with the latter suggesting their potential to resolve a conjectured minimax gap.

Within deterministic settings, substantial theory has been developed to understand how to construct schedules with accelerated guarantees. Grimmer, Shu, and Wang \cite{grimmer2024composing} and Zhang and Jiang~\cite{zhang2026} gave general frameworks for composing shorter schedules to such ends. Composing operations, in particular the so-called s-composition, will also play a role in our randomized development:

In \cite{grimmer2024composing}, the notion of an s-composable stepsize schedule was defined for $h = (h_0, \dots, h_{N-1}) \in \R^{N}_{\ge 0}$. For any such $h$, we let the weight of $h$ be $\eta = 1 + \sum_{i=0}^{N-1} h_i$. The stepsize schedule $h$ is s-composable if $\eta = \prod_{i=0}^{N-1}(h_i - 1)^{-1}$, and  gradient descent with this stepsize schedule satisfies the following guarantee:
\[
    (\eta-1) (f_N - f_\star) + \frac{L \eta (\eta-1)}{2} \|g_N\|^2 + \frac{L}{2}\|x_N - x_\star\|^2 \le \frac{L}{2}\|x_0 - x_\star\|^2.
\]

Being s-composable implies both a normalized gradient norm and a normalized function value rate of decrease.
\begin{theorem}[Proposition 1 in \cite{grimmer2024composing}]
    If $h$ is an s-composable stepsize schedule of weight $\eta$, then 
    \[
        f_N - f_\star \le \frac{L\|x_0 - x_\star\|^2}{2\eta}, 
    \]
    and
    \[
        \frac{1}{2}\|g_N\|^2 \le \frac{f_0 - f_\star}{L\eta}. 
    \]
\end{theorem}

In generalization of s-composability to randomized sequences, it will be useful to have an alternative definition of s-composability.
Using the work of \cite{grimmer2024composing}, it can also be shown that for any s-composable $h$, the following inequality holds for every $u \in \R^d$:
\[
    \eta (\phi(u) - \phi_N) + \frac{L}{2}(\|x_0 - u\|^2 - \eta^2 \|g_N\|^2 - \|x_N^+ - u\|^2) \ge 0.
\]
If $u = x_\star$, then this is equivalent to the guarantee associated to s-composable sequences.
We will want even one more modification to this formulation of the s-composable inequality. If we take the infimum of the left over $u$ and perform some algebraic manipulations, we obtain
\[
    \frac{\eta}{L} \left( \phi_N - \inf_{u }\left\{\phi(u) - \frac{L}{\eta}\langle x_0 - x_N^+, u \rangle\right\} - \frac{L}{\eta}\langle x_0 - x_N^+, x_N^+ \rangle\right) \le \frac{1}{2}(\|x_0 - x_N^+\|^2 - \eta^2 \|g_N\|^2).
\]
We define the Fenchel conjugate of $\phi$ to be
\[
    \phi^*(m) = \sup_{u } \langle m, u \rangle - \phi(u),
\]
which makes this inequality equivalent to
\[
    \phi^*\left(\frac{L(x_0 - x_N^+)}{\eta}\right) + \phi_N -\left \langle \frac{L(x_0 - x_N^+)}{\eta}, x_N^+\right \rangle \le \frac{L}{2\eta}(\|x_0 - x_N^+\|^2 - \eta^2 \|g_N\|^2).
\]
The expression on the left hand side is known as the Fenchel-Young gap, and by Fenchel's inequality it is always nonnegative.

Any two s-composable stepsize schedules can be \emph{composed}, i.e. if $h^{(1)}$ and $h^{(2)}$ are two such s-composable stepsize schedules of weights $\eta_1$ and $\eta_2$ respectively, then we can form a single stepsize schedule so that 
\[
    h^{(1)} \join h^{(2)} = [h^{(1)} \; 1+\sigma \; h^{(2)}],
\]
where $\sigma$ satisfies the condition that $\sigma (\eta_1 + \sigma + \eta_2) = \eta_1 \eta_2$, and $[a \; b]$ denotes the concatenation operation between $a$ and $b$. The result is an s-composable stepsize schedule with weight $\sigma + \eta_1 + \eta_2 = \frac{\eta_1\eta_2}{\sigma}$.
If $\eta_1 = \eta_2$, then the value of $\sigma$ is $(\sqrt{2}-1)\eta_1$.

%% file: randomized_ogm.tex
\section{Randomized Methods for Gradient Norm Minimization} \label{sec:random_ogmg}
As our first technical result, we prove Theorem~\ref{thm:random_ogm_g}. To do so, we will present a randomized first-order method which guarantees that 
\[
\frac{\E[\|\nabla f(x_N)\|^2]}{2L} \le \frac{2 - \epsilon + o(1)}{N^2} (f(x_0) - f(x_\star))
\]
for some $\epsilon > 0$, in particular $\epsilon=0.012$.
Our construction consists of two FSFOMs: algorithms A and B. These algorithms cannot individually guarantee that $\frac{L\|g_N\|^2}{2(f_0 - f_*)}$ is sufficiently small. However, they will be arranged such that they offer complementary guarantees that combine to give us the desired bound. Below, we first provide a sketch of our analysis and then proceed to formally define the two algorithms $A$ and $B$.

\subsection{High-level Algorithmic and Analytic Approach}

As a starting point, let us consider the lemniscate method, defined in \cite[Section 4.1]{kim2026lemniacc}. While this method is meant to minimize the final gradient norm relative to the distance from the starting point to the minimizer, it offers the somewhat stronger guarantee that for any $y \in \R^d$,
\[
\frac{1}{2}\|g_N\|^2 \le \frac{(\phi(y) - f_*)}{L\Omega_{N}} + \frac{\|x_0 - y\|^2}{2\Omega_{N}^2}.
\]
Here $\Omega_{N} > (N+1)^2/\varpi^2$ where $\varpi\approx2.62206$ is the lemniscate
constant, see \cite[Corollary 2]{kim2026lemniacc}.
Hence, fixing $y=x_\star$, this gives an $O(N^{-4})$ guarantee on the gradient norm squared relative to the initial distance squared.

Since this inequality holds for every $y \in \R^d$, we may minimize the right-hand-side over $y$ to obtain
\begin{align*}
	\frac{1}{2}\|g_N\|^2
	&\leq \frac{1}{L\Omega_N}
	\left(
	\min_{y \in \R^d}
	\left\{
	\phi(y) + \frac{L}{2\Omega_N}\|x_0-y\|^2
	\right\}
	- f_*
	\right)\\
	&= \frac{\phi_{L/\Omega_N}(x_0)-f_*}{L\Omega_N}.
\end{align*}
Given a first algorithm with such a guarantee, we then seek a second ``dream'' algorithm offering a complementary guarantee that 
\begin{align*}
	\frac{1}{2}\|g_N\|^2 \le \frac{f_0 - \phi_{L/\Omega_N}(x_0)}{LK},
\end{align*}
where $K$ is very large, ideally growing with $N^2$. Given a bound on $f_0-f_\star$, these two algorithms provide a natural hedge. When $\phi_{L/\Omega_N}(x_0)$ is small, nearing $f_\star$, the first algorithm (Lemniscate) offers a strong guarantee since its numerator is especially small. When $\phi_{L/\Omega_N}(x_0)$ is large, nearing $f_0$, the second dreamed-up algorithm becomes attractive.

We can explicitly benefit from this hedge through randomization: Select the lemniscate algorithm with probability $\frac{\Omega_N}{K + \Omega_N}$ and this dream algorithm with probability $\frac{K}{K + \Omega_N}$. Then running the resulting algorithm would guarantee in expectation that 
\begin{align*}
	\frac{1}{2}\E[\|g_N\|^2] \le \frac{\Omega_N}{K + \Omega_N}\left(\frac{\phi_{L/\Omega_N}(x_0)-f_*}{L\Omega_N}\right) + \frac{K}{K + \Omega_N} \left(\frac{f_0 - \phi_{L/\Omega_N}(x_0)}{LK}\right)= \frac{f_0 - f_*}{L(K + \Omega_N)}.
\end{align*}
Ideally, by finding an algorithm with sufficiently large $K$, one could derive a strict performance improvement.

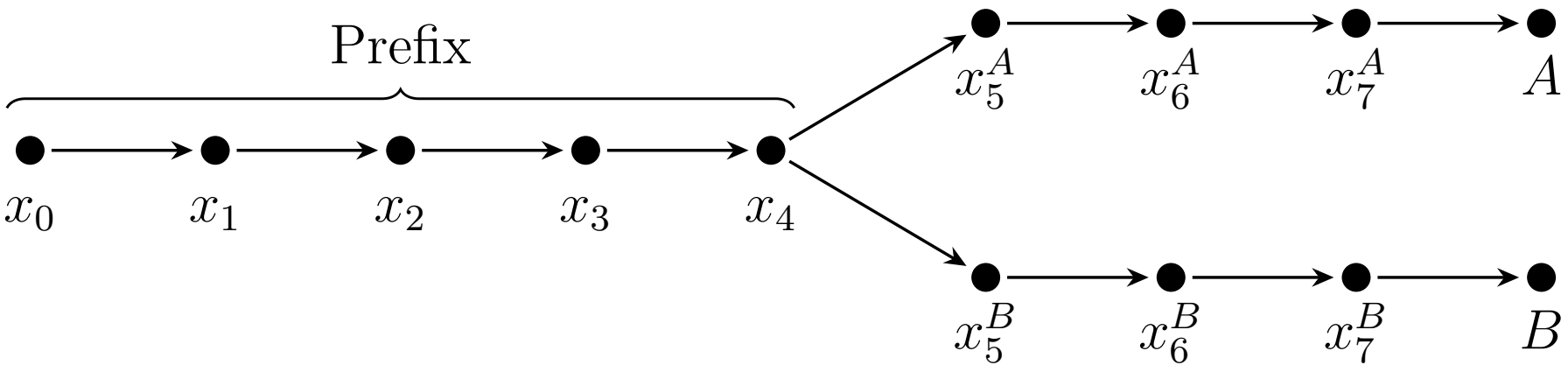
\begin{figure}[H]
	\centering
	\begin{tikzpicture}[
		x=1.40cm, y=.96cm,
		point/.style={
			circle, fill=black,
			inner sep=0pt, outer sep=0pt,
			minimum size=6.2pt
		},
		name below/.style={
			below=3pt, inner sep=0pt, font=\large,
			text height=9pt, text depth=3pt
		},
		dependency/.style={
			line width=.65pt,
			-{Stealth[length=4.7pt,width=4pt]},
			shorten <=1.5pt, shorten >=1.7pt
		}
		]
		
		\foreach \i in {0,...,4}{
			\node[point] (q\i) at (\i,0) {};
			\node[name below] at (q\i.south) {$x_{\i}$};
		}
		
		\foreach \i/\j in {0/1,1/2,2/3,3/4}{
			\draw[dependency] (q\i) -- (q\j);
		}
		
		\draw[decorate, decoration={brace,amplitude=4pt},
		line width=.55pt]
		([xshift=-5pt,yshift=6pt]q0.north) --
		([xshift=5pt,yshift=6pt]q4.north)
		node[midway,above=6pt,font=\large] {Prefix};
		
		\foreach \branch/\level in {A/1,B/-1}{
			\foreach \i in {5,6,7}{
				\node[point] (\branch\i) at (\i+.16,\level) {};
				\node[name below] at (\branch\i.south)
				{$x_{\i}^{\branch}$};
			}
			
			\node[point] (out\branch) at (8.16,\level) {};
			\node[name below] at (out\branch.south) {$\branch$};
			
			\draw[dependency] (q4) -- (\branch5);
			\draw[dependency] (\branch5) -- (\branch6);
			\draw[dependency] (\branch6) -- (\branch7);
			\draw[dependency] (\branch7) -- (out\branch);
		}
		
	\end{tikzpicture}
	\caption{A dependency diagram showing which queries depend on each other in algorithms A and B.}
	\label{fig:branch}
\end{figure}

This is indeed the basic idea of the algorithm and analysis. Unfortunately, no algorithm seems to exist playing the exact role of the dream algorithm above with a good enough guarantee to improve the constant of OGM-G. The main modification we will need to make to this picture is to initialize these algorithms using the output of another FSFOM, which we refer to as the \emph{prefix}. The diagram in \cref{fig:branch} shows this situation.

The algorithm used to define the prefix is essentially OGM-G with a different initialization of the $\theta$ variables. After $s N$ iterations of this prefix, we will randomly choose to proceed along one of two continuations: either we will continue along algorithm $A$ or we will continue along algorithm $B$. Algorithm $A$ will be a modification of OGM-G, which achieves a guarantee similar to the dream algorithm described above. Algorithm $B$ will consist of the prefix, followed by a run of the lemniscate algorithm whose initialization is computed by the prefix. Note that in this diagram, we do not need to choose which of algorithms $A$ and $B$ we use until after $s N$ iterations have been completed, but the random choice does not depend on the data provided by the function. Indeed, we can choose which continuation to take at the very beginning of the algorithm, independent of the given problem.

We will develop the analyses of algorithms $A$ and $B$ in the next two sections. Then, we will combine them to arrive at our final proof of \cref{thm:random_ogm_g}.
\begin{remark}
	The parameters chosen for this particular implementation of the algorithm are not optimized to reduce the constant. Further improvements to the constant can be made by modifying the structure of the algorithm to include more branches and to increase the number of descendants at each branch.
\end{remark}

\subsection{The Prefix, Algorithm A, and their Analysis (Lemma~\ref{lem:algorithm_a_guarantee})}
We will define a variant of OGM-G (recalled in Section~\ref{subsec:ogmg}), which we will term algorithm $A$. Note that this algorithm includes the prefix, described above, which will be repeated by algorithm $B$. Algorithm $A$ is parameterized by two quantities: a sufficiently small scalar $\gamma$ controlling the algorithm's $\theta_k$ parameter sequence and a fraction $s\in (0,1)$ determining the length of the prefix as $s N$. While we leave these general in our analysis, for our ultimate theorem, it will suffice to set them as
\begin{equation} \label{eq:parameter-choices}
	\gamma = \frac{225}{N^4}, \qquad s = \frac{3}{4}.
\end{equation}

Algorithm $A$ proceeds in two phases: Initially, in the prefix, the algorithm updates following the same form as OGM-G with a modified recurrence to define $\theta_k$. Thereafter, the method's recurrence defining $\theta_k$ changes along with the coefficients defining $x_k$ and the formula defining $z_k$. Formally, we define $\theta_0, \dots, \theta_N$ using the following recurrence
\[
\begin{cases}
	\theta_0^2 - \theta_0 = 2\theta_1^2\\
	\theta_k^2 - \theta_k = \theta_{k+1}^2 \text{ for } s N > k \ge 1  \\
	(\theta_k^2 - \theta_{k+1}^2)^2 + \gamma \theta_k^4 (1+4\theta_{k+1}^2) = \theta_k^2 \text{ if }k \ge s N,
\end{cases}
\]
together with the boundary condition that $\theta_N^2 = \frac{1}{1+\gamma}$.  Note that if $\gamma = 0$, this recovers the updates for OGM-G.
We can solve the final equations above for $\theta_k^2$ with $k\geq s N$ to get
\[
\theta_k^2 =
\frac{
	1 + 2\theta_{k+1}^2
	+ \sqrt{(1+4\theta_{k+1}^2)(1-4\gamma\theta_{k+1}^4)}
}{
	2\left(1+\gamma(1+4\theta_{k+1}^2)\right)
}.
\]
This is well defined and nonnegative whenever $1-4\gamma\theta_{k+1}^4 > 0$ for each $k\geq s N$ and, in particular, under the choice~\eqref{eq:parameter-choices} for $N\geq 16$.

Based on this $\theta_k$ sequence, algorithm $A$ initializes with $z_0 = x_0$ and $z_1 = z_0 - \frac{\theta_0 + 1}{2}g_0$ and then iterates
\begin{align}
	x_{k} &= \begin{cases}
		\left(1 - \frac{1}{\theta_k}\right)^2x_{k-1}^+ + \left[ 1- \left(1 - \frac{1}{\theta_k}\right)^2\right]z_k &\text{ for } 1 \leq k < s N \\
		(1-\alpha_k)x_{k-1}^++\alpha_k z_k &\text{ for } k \ge s N 
	\end{cases}\notag\\
	z_{k+1} &= \begin{cases}
		z_k - \theta_k g_k &\text{ for } 1 \leq k < s N \\
		z_k - \beta_k g_k + \frac{\beta_k-\theta_k^2+\theta_{k+1}^2}{\theta_k^2}(x_{k-1}^+-z_k) &\text{ for }k \ge s N
	\end{cases}\label{eq:A_update},
\end{align}
with the following pair of scalar parameters used to simplify notation after the prefix concludes
\[
\alpha_k = \frac{2(\theta_k^2-\theta_{k+1}^2)-1}{\theta_k^2}, \qquad \alpha_N = 1-\gamma, \qquad 
\beta_k = 1+\theta_{k+1}^2 \frac{1-\frac{\theta_{k+1}^2}{\theta_k^2} + 2\gamma\theta_{k+1}^2}{1-4\gamma\theta_{k+1}^4}.
\]
We denote the final iterate reached by algorithm $A$ by $x_A = x_N$ and similarly denote $\phi_A = \phi_N$.
An important reference point for our analysis is computed by the prefix: let $c = 2z_{s N} - x_{s N - 1}^+$. 
Algorithm $A$ then guarantees the following whenever it is run.
\begin{lemma} \label{lem:algorithm_a_guarantee}
	The output of algorithm $A$, defined by the update \eqref{eq:A_update}, is guaranteed to satisfy 
	\[
	\frac{1}{2}\|g_N\|^2 \le \frac{1}{L\theta_0^2}(f_0 - \phi_A) - \frac{\gamma}{2} \|c - x_A^+\|^2.
	\]
	Moreover, under the particular parameter selection~\eqref{eq:parameter-choices}, $\theta_0^2 \geq (253/512)N^2$ for $N\geq 16$.
\end{lemma}
\begin{proof}
	Recall that the OGM-G potential is defined for $k \ge 1$ to be
	\[
	U_k = \frac{1}{\theta_k^2} \left[\phi_k - \phi_{N} + L\langle g_k, x_{k-1}^+ - x_k^+\rangle\right] + \frac{L}{\theta_k^4}\langle z_k - x_{k-1}^+, z_k - x_N^+\rangle.
	\]
	and at $k=0$ by $U_0 = \frac{2}{\theta_0^2}(f_0 - \phi_N)$.
	We define a new potential for algorithm $A$, varying between the prefix and the remainder of the method, as
	\begin{align*}
		U_k^{\gamma} &=  \begin{cases}
			U_k - \gamma L \|2 z_{s N} - x_{s N-1}^+ - x_N^+\|^2 & \text{ for } 0 \leq k < s N \\
			U_k - \gamma L \|2 z_{k} - x_{k-1}^+ - x_N^+\|^2 & \text{ for } k \ge s N.
		\end{cases}
	\end{align*}
	We prove the claimed convergence result by showing that
	\begin{equation}\label{eq:aogm_g_potential}
		L\|g_N\|^2 = U_N^{\gamma} \le U_{N-1}^{\gamma} \le \dots \le U_{0}^{\gamma}.
	\end{equation}
	Note that for the prefix $0 \leq k < s N$,  the needed monotonicity reduces to the OGM-G recurrence, $U_k^{\gamma} - U_{k+1}^{\gamma} = U_k - U_{k+1} \ge 0$. The remaining inequalities follow from the defined updates~\eqref{eq:A_update} after the prefix, $k \ge s N$. Namely,
	\[
	U_{k}^{\gamma} - 
	U_{k+1}^{\gamma} = \frac{1}{\theta_{k+1}^2}Q_{k,k+1} + \left(\frac{1}{\theta_{k+1}^2}-\frac{1}{\theta_{k}^2}\right)Q_{N,k} \ge 0
	\]
	for each $k$.
	
	Observe that at the final iteration, when $k = N$, we have that $\alpha_k = 1-\gamma$ and so $ x_N = \gamma x_{N-1}^+ + (1-\gamma)z_N$. Plugging this into the definition of $U_N^{\gamma}$ yields $ U_N^{\gamma} = L \|g_N\|^2$.
	Comparing the left and the right sides of \eqref{eq:aogm_g_potential}, we arrive at the claimed convergence bound
	\[
	L\|g_N\|^2 \le U_0 - \gamma L \|2z_{s N} - x_{s N - 1}^+ - x_N^+\|^2 = \frac{2}{\theta_0^2}(f_0 - \phi_N) - \gamma L \|2z_{s N} - x_{s N - 1}^+ - x_N^+\|^2.
	\]
	
	Finally, we verify the claimed lower bound on $\theta_0$ under the particular parameter selection~\eqref{eq:parameter-choices} for $N\geq 16$. For $s N\le k<N$, write $j=N-k+1$. Whenever $2\theta_k<j$, the recurrence gives
	$2(\theta_k-\theta_{k+1})\ge\sqrt{1-\gamma\theta_k^2(1+4\theta_{k+1}^2)}$.
	Consequently, in all cases,
	\[
	(j-2\theta_k)_+-(j-1-2\theta_{k+1})_+
	\le 1-\sqrt{1-\frac{225j^2(1+j^2)}{4N^4}}
	\le
	\begin{cases}
		\dfrac{30}{N^4}(j^4+j^2), &j\le N/4,\\[3pt]
		\dfrac12, &j=N/4+1
	\end{cases}
	\]
	where $a_+=\max\{a,0\}$. The first inequality is immediate if $2\theta_k\ge j$. For the second, the quantity subtracted from $1$ under the radical is at most $15/64$ in the first case and $3/4$ in the second, and $1-\sqrt{1-u}\le8u/15$ on $[0,15/64]$. Since $2\theta_N\ge1$ and $2(\theta_k-\theta_{k+1})\ge1$ for $1\le k<s N$, summing gives
	\[
	\begin{aligned}
		\sqrt2\,\theta_0
		\ge 2\theta_1+\frac1{\sqrt2}
		&\ge N+\frac1{\sqrt2}-\frac12
		-\frac{30}{N^4}\sum_{j=1}^{N/4}(j^4+j^2)\\
		&\ge N+\frac1{\sqrt2}-\frac12
		-\frac{3N}{512}-\frac{75}{512}
		\ge \frac{509}{512}N,
	\end{aligned}
	\]
	bounding $\sum_{j=1}^m(j^4+j^2)\le m^5/5+m^4+m^3$. Thus $\theta_0^2\ge\tfrac12(509/512)^2N^2>(253/512)N^2$.
	
\end{proof}

\subsection{Algorithm B and its Analysis (Lemma~\ref{lem:algorithm_b_guarantee})}
As in algorithm $A$, the first $s N$ iterations of algorithm $B$ will be a modified OGM-G, using parameters $\theta_0, \dots, \theta_{s N}$ defined in algorithm $A$. After iteration $s N$, this run of OGM-G has produced a query point $x_{s N - 1}$ and a momentum vector $z_{s N}$. We recall that $c = 2z_{s N} - x_{s N - 1}^+$. Algorithm $B$ consists of this prefix, followed by a run of the lemniscate algorithm for $(1-s) N$ iterations starting from the reference point $c$.

The strengthened lemniscate algorithm's guarantee~\cite[Lemmas 2 and 3]{kim2026lemniacc} implies that for any $y$, 
\[
\frac{1}{2}\|g_N\|^2 \le \frac{(\phi(y) - f_*)}{L\Omega_{(1-s)N}} + \frac{\|c - y\|^2}{2\Omega_{(1-s)N}^2}.
\]
Applied to the point $y = x_A^+$, where $x_A$ is the output of algorithm $A$, this gives the following bound.
\begin{lemma} \label{lem:algorithm_b_guarantee}
	The output of algorithm $B$ is guaranteed to satisfy 
	\[
	\frac{1}{2}\|g_N\|^2 \le \frac{(\phi_A - f_*)}{L\Omega_{(1-s)N}} + \frac{\|c - x_A^+\|^2}{2\Omega_{(1-s)N}^2}.
	\]
\end{lemma}

\subsection{Proof of \cref{thm:random_ogm_g}}
When applied, algorithms $A$ and $B$ are guaranteed to have final gradients that satisfy
\[
\frac{1}{2}\|g_N\|^2 \le \frac{f_0 - \phi_A}{L\theta_0^2} - \frac{\gamma}{2} \|c - x_A^+\|^2 \qquad \text{and} \qquad \frac{1}{2}\|g_N\|^2 \le \frac{\phi_A - f_*}{L\Omega_{(1-s)N}} + \frac{\|c - x_A^+\|^2}{2\Omega_{(1-s)N}^2}
\]
by Lemmas~\ref{lem:algorithm_a_guarantee} and~\ref{lem:algorithm_b_guarantee}, respectively.
Consider the randomized algorithm that runs algorithm $A$ with probability $p_A = \frac{\theta_0^2}{\theta_0^2 + \Omega_{(1-s)N}}$ and algorithm $B$ with probability $p_B = \frac{\Omega_{(1-s)N}}{\theta_0^2 + \Omega_{(1-s)N}}$. This overall algorithm guarantees that
\begin{align*}
	\frac{1}{2}\E[\|g_N\|^2] &\le p_A\left(\frac{f_0 - \phi_A}{L\theta_0^2} - \frac{\gamma}{2} \|c - x_A^+\|^2\right) + p_B \left(\frac{\phi_A - f_*}{L\Omega_{(1-s)N}} + \frac{\|c - x_A^+\|^2}{2\Omega_{(1-s)N}^2}\right)\\
	&=\frac{f_0 - f_*}{L(\theta_0^2 + \Omega_{(1-s)N})} -\frac{\gamma\theta_0^2 - \Omega_{(1-s)N}^{-1}}{2(\theta_0^2+\Omega_{(1-s)N})}\|c-x_A^+\|^2.
\end{align*}
Under the condition $\Omega_{(1-s)N}^{-1} \leq \gamma \theta_0^2$, the second term above is nonpositive and can be omitted. Thus, we arrive at a guarantee on the expected gradient norm squared of $(f_0 - f_*)/(L(\theta_0^2 + \Omega_{(1-s)N}))$.

Suppose $N\geq 16$. Under the parameter selection~\eqref{eq:parameter-choices}, we have that $\theta_0^2 \geq (253/512)N^2$ and $\Omega_{(1-s)N} > (5/552)N^2$. These values satisfy the needed condition and so provide a rate. Plugging these two lower bounds in, the above guarantee becomes
\begin{align*}
	\frac{1}{2}\E[\|g_N\|^2] &\le \frac{35328}{17777}\frac{f_0 - f_*}{LN^2} \leq   1.9873\, \frac{f_0 - f_*}{LN^2}.
\end{align*}

%% file: conclusions.tex
\section{Conclusions}
This paper shows that allowing randomness in first-order methods can produce results which strictly exceed those possible with fixed step first-order methods.
Randomized algorithms in turn seem to allow for many more design choices than optimal fixed step methods do, and much work will be needed to develop principles for navigating that design space.

%% file: references.bib
@article{altschuler2026hedging-news,
  author  = {Altschuler, Jason M. and Parrilo, Pablo A.},
  title   = {Stepsize Hedging: An Alternative Mechanism
             for Accelerating Gradient Descent},
  journal = {{ICS} News: {INFORMS} Computing Society Newsletter},
  year    = {2026},
  month   = jun,
  pages   = {19--27},
  url     = {https://higherlogicdownload.s3.amazonaws.com/INFORMS/a4f852dd-2bdc-46bc-98e7-47e7d7c12752/UploadedImages/ICSNews_June2026.pdf}
}

@article{grimmer2026subgameperfection-news,
  author  = {Grimmer, Benjamin and Shu, Kevin
             and Wang, Alex L.},
  title   = {Subgame Perfection and Dynamic Optimality
             in Optimization},
  journal = {{SIAG} on Optimization Views and News},
  year    = {2026},
  month   = jul,
  volume  = {34},
  number  = {1},
  pages   = {2--8},
  url     = {https://siagoptimization.github.io/assets/views/ViewsAndNews-34-1.pdf}
}

@article{zhang2026,
  author  = {Zhang, Zehao and Jiang, Rujun},
  title   = {Accelerated Gradient Descent by Concatenation of Stepsize Schedules},
  journal = {SIAM Journal on Optimization},
  year    = {2026},
  volume  = {36},
  number  = {2},
  pages   = {1182--1210},
  doi     = {10.1137/25M173898X}
}

@article{Polyak1963,
	author={Polyak, Boris T},
	title="  Gradient methods for the minimisation of functionals",
	journal="USSR Computational Mathematics and Mathematical Physics",
	ISSN="",
	publisher="",
	year="1963",
	month="",
	volume="3",
	number="4",
	pages="864--878",
	DOI="",
}

@misc{divilkovskiy2026adaptivegradientdescentbreaks,
      title={Adaptive Gradient Descent Breaks the Silver Rate}, 
      author={Maxim Divilkovskiy},
      year={2026},
      eprint={2612.38130},
      archivePrefix={arXiv},
      primaryClass={math.OC},
      url={https://arxiv.org/abs/2612.38130}, 
}

@misc{grimmer2026exacttheoryoptimalstepsizes,
	title={Exact Theory and Optimal Stepsizes for Stochastic Gradient Descent in Smooth Convex Minimization}, 
	author={Benjamin Grimmer and Qining Shen},
	year={2026},
	eprint={2610.42048},
	archivePrefix={arXiv},
	primaryClass={math.OC},
	url={https://arxiv.org/abs/2610.42048}, 
}

@misc{jeong2026silverratesharpgradient,
      title={Silver rate is sharp for gradient descent}, 
      author={Yechan Jeong and Youngjoon Hong},
      year={2026},
      eprint={2611.30100},
      archivePrefix={arXiv},
      primaryClass={math.OC},
      url={https://arxiv.org/abs/2611.30100}, 
}

@book{nemirovsky1983complexity,
 author={Nemirovsky, A. S. and Yudin, D. B.},
 title={Problem Complexity and Method Efficiency in Optimization},
 publisher={Wiley}, address={New York}, year={1983}
}

@article{nesterov1983method,
 author={Nesterov, Yu. E.},
 title={A method of solving a convex programming problem with convergence rate {$O(1/k^2)$}},
 journal={Doklady Akademii Nauk SSSR}, volume={269}, number={3}, pages={543--547}, year={1983}
}

@misc{bauschke2010baillon,
 author={Bauschke, Heinz H. and Combettes, Patrick L.},
 title={The {Baillon--Haddad} theorem revisited},
 year={2009}, howpublished={arXiv:0906.0807},
 doi={10.48550/arXiv.0906.0807}, url={https://arxiv.org/abs/0906.0807}
}

@misc{drori2014performance,
 author={Drori, Yoel and Teboulle, Marc},
 title={Performance of first-order methods for smooth convex minimization: A novel approach},
 year={2012}, howpublished={arXiv:1206.3209},
 doi={10.48550/arXiv.1206.3209}, url={https://arxiv.org/abs/1206.3209}
}

@misc{kim2016ogm,
 author={Kim, Donghwan and Fessler, Jeffrey A.},
 title={Optimized first-order methods for smooth convex minimization},
 year={2014}, howpublished={arXiv:1406.5468},
 doi={10.48550/arXiv.1406.5468}, url={https://arxiv.org/abs/1406.5468}
}

@misc{taylor2017interpolation,
 author={Taylor, Adrien B. and Hendrickx, Julien M. and Glineur, Fran{\c c}ois},
 title={Smooth strongly convex interpolation and exact worst-case performance of first-order methods},
 year={2015}, howpublished={arXiv:1502.05666},
 doi={10.48550/arXiv.1502.05666}, url={https://arxiv.org/abs/1502.05666}
}

@misc{drori2017exact,
 author={Drori, Yoel},
 title={The exact information-based complexity of smooth convex minimization},
 year={2016}, howpublished={arXiv:1606.01424},
 doi={10.48550/arXiv.1606.01424}, url={https://arxiv.org/abs/1606.01424}
}

@misc{kim2018ogmg,
 author={Kim, Donghwan and Fessler, Jeffrey A.},
 title={Optimizing the efficiency of first-order methods for decreasing the gradient of smooth convex functions},
 year={2018}, howpublished={arXiv:1803.06600},
 doi={10.48550/arXiv.1803.06600}, url={https://arxiv.org/abs/1803.06600}
}

@misc{lee2021geometric,
 author={Lee, Jongmin and Park, Chanwoo and Ryu, Ernest K.},
 title={A geometric structure of acceleration and its role in making gradients small fast},
 year={2021}, howpublished={arXiv:2106.10439},
 doi={10.48550/arXiv.2106.10439}, url={https://arxiv.org/abs/2106.10439}
}

@misc{kim2023duality,
 author={Kim, Jaeyeon and Ozdaglar, Asuman and Park, Chanwoo and Ryu, Ernest K.},
 title={Time-reversed dissipation induces duality between minimizing gradient norm and function value},
 year={2023}, howpublished={arXiv:2305.06628},
 doi={10.48550/arXiv.2305.06628}, url={https://arxiv.org/abs/2305.06628}
}

@misc{altschuler2023silver,
 author={Altschuler, Jason M. and Parrilo, Pablo A.},
 title={Acceleration by stepsize hedging {II}: Silver stepsize schedule for smooth convex optimization},
 year={2023}, howpublished={arXiv:2309.16530},
 doi={10.48550/arXiv.2309.16530}, url={https://arxiv.org/abs/2309.16530}
}

@misc{grimmer2024composing,
 author={Grimmer, Benjamin and Shu, Kevin and Wang, Alex L.},
 title={Composing optimized stepsize schedules for gradient descent},
 year={2024}, howpublished={arXiv:2410.16249},
 doi={10.48550/arXiv.2410.16249}, url={https://arxiv.org/abs/2410.16249}
}

@misc{altschuler2024arcsine,
 author={Altschuler, Jason M. and Parrilo, Pablo A.},
 title={Acceleration by random stepsizes: Hedging, equalization, and the arcsine stepsize schedule},
 year={2024}, howpublished={arXiv:2412.05790},
 doi={10.48550/arXiv.2412.05790}, url={https://arxiv.org/abs/2412.05790}
}

@misc{kim2026lemniacc,
 author={Kim, Heechang and Ryu, Ernest K. and {Das Gupta}, Shuvomoy},
 title={A domain-specific harness for end-to-end automation of optimization research},
 year={2026}, howpublished={arXiv:2608.07407},
 doi={10.48550/arXiv.2608.07407}, url={https://arxiv.org/abs/2608.07407}
}

@misc{grimmer2026minimax,
 author={Grimmer, Benjamin and Jo, Sunghyeon and Park, Chanwoo},
 title={On minimax optimality and uniqueness of fixed-step first-order methods for smooth convex optimization},
 year={2026}, howpublished={arXiv:2609.07671},
 doi={10.48550/arXiv.2609.07671}, url={https://arxiv.org/abs/2609.07671}
}

@misc{ye2026silver,
 author={Ye, Yuhan and Liu, Kaizhao},
 title={Silver rate is (almost) optimal for gradient descent},
 year={2026}, howpublished={arXiv:2609.09152},
 doi={10.48550/arXiv.2609.09152}, url={https://arxiv.org/abs/2609.09152}
}

@article{grimmer2025accelerated,
  title={Accelerated objective gap and gradient norm convergence for gradient descent via long steps},
  author={Grimmer, Benjamin and Shu, Kevin and Wang, Alex L},
  journal={INFORMS Journal on Optimization},
  volume={7},
  number={2},
  pages={156--169},
  year={2025},
  publisher={INFORMS}
}
